\documentclass[11pt,a4paper]{article}
\usepackage[T1]{fontenc}
\usepackage{lmodern}
\usepackage[margin=1in]{geometry}
\usepackage{amsmath,amssymb,amsthm}
\usepackage{microtype}
\usepackage{enumitem}
\usepackage{cite}
\usepackage[hidelinks]{hyperref}
\hypersetup{pdftitle={Variance Reduction Note 7: The Convergence of Prox-SVRG},pdfauthor={Kamran Fareed and Alina Lodhi}}
\newtheorem{assumption}{Assumption}
\newtheorem{lemma}{Lemma}
\newtheorem{theorem}{Theorem}
\newcommand{\E}{\mathbb{E}}
\newcommand{\R}{\mathbb{R}}
\newcommand{\norm}[1]{\left\|#1\right\|}
\newcommand{\ip}[2]{\left\langle #1,#2\right\rangle}
\newcommand{\eps}{\varepsilon}
\setlist[itemize]{leftmargin=1.4em,itemsep=2pt,topsep=4pt,parsep=0pt}
\title{Variance Reduction Note 7: The Convergence of Prox-SVRG}
\author{Kamran Fareed \qquad Alina Lodhi\\
University of Agriculture Faisalabad\\
{\small kamrafareed96@gmail.com \qquad xieyunqi27@gmail.com}}
\date{}

\begin{document}
\maketitle
\vspace{-2em}
\begin{abstract}
A sparse optimum may have a nonzero loss gradient. At such a point a
convergence test based on that gradient would ask the algorithm to keep
moving. The stochastic variance-reduced gradient (SVRG) estimator
approximates the gradient of the smooth loss. Proximal SVRG
(Prox-SVRG) follows this estimate with a proximal step for the
regularizer. We derive the fixed-point condition
that identifies a solution and follow two stochastic steps across a
soft threshold. The example shows why an unbiased gradient estimate
can give a biased proximal displacement. For convex smooth components
and a strongly convex composite objective, we prove geometric decay of
the objective gap at averaged epoch snapshots. The proof identifies
where the regularizer enters the variance bound and how to control the
dependence between a gradient error and the point produced by that error.
\end{abstract}

\section{What vanishes at a regularized solution?}
Consider a regularized finite sum
\begin{equation}\label{eq:problem}
  \min_{x\in\R^d} P(x):=F(x)+R(x),\qquad
  F(x)=\frac1n\sum_{i=1}^n f_i(x).
\end{equation}
In the smooth problems of Notes~4--6, the full gradient at a solution
was zero. With an absolute-value penalty, a coordinate of the solution
can be zero while the corresponding derivative of the loss lies
anywhere in an interval. For example, minimizing
$F(x)+\lambda|x|$ on the line gives $x_\star=0$ whenever $F$ is
convex and differentiable and $|F'(0)|\leq\lambda$. The interval
comes from the possible slopes of the penalty at zero.

\begin{assumption}\label{ass:composite}
Each $f_i:\R^d\to\R$ is differentiable and convex with an
$L$-Lipschitz gradient, $L>0$. The regularizer
$R:\R^d\to(-\infty,+\infty]$ is proper, closed, and convex.
Its proximal operator can be evaluated exactly. The composite
objective $P$ attains its minimum and is $\mu$-strongly convex for
some $\mu>0$. Write $x_\star$ for its unique minimizer and
$h(x)=P(x)-P(x_\star)$ for its objective gap. Norms are Euclidean.
\end{assumption}
Strong convexity can come from either term in \eqref{eq:problem}.
For instance, adding $\mu\norm{x}^2/2$ to a convex penalty supplies
curvature even when the data provide none in some directions.
Allowing $R$ to take the value $+\infty$ also covers constrained problems.
If $R$ is the indicator of a nonempty closed convex set, its proximal
operator is Euclidean projection onto that set.

For $\eta>0$, define the proximal operator and the full proximal
gradient mapping by
\begin{align}
 \operatorname{prox}_{\eta R}(u)
   &=\mathop{\rm argmin}_{y\in\R^d}
          \left\{R(y)+\frac{1}{2\eta}\norm{y-u}^2\right\},
                                                    \label{eq:prox}\\
 G_\eta(x)&=\frac{x-\operatorname{prox}_{\eta R}
                    (x-\eta\nabla F(x))}{\eta}.     \label{eq:mapping}
\end{align}
The minimizer in \eqref{eq:prox} is unique. Its optimality condition
is $(u-y)/\eta\in\partial R(y)$, where $\partial R$ denotes the
convex subdifferential. In \eqref{eq:mapping} this gives
\[
 G_\eta(x)=0
 \quad\Longleftrightarrow\quad -\nabla F(x)\in\partial R(x)
 \quad\Longleftrightarrow\quad x=x_\star .
\]
Indeed, the differentiability of the finite-valued convex function
$F$ gives $\partial P(x)=\nabla F(x)+\partial R(x)$. When $R=0$,
\eqref{eq:mapping} reduces to $\nabla F(x)$. For a general $R$, it
measures the displacement after a full-gradient step and the action of
the regularizer. At a solution those two effects balance.

\section{The epoch update and a soft-threshold example}
Prox-SVRG, introduced by Xiao and Zhang \cite{proxsvrg2014}, uses the
snapshot control variate of Johnson and Zhang \cite{svrg2013} for the
smooth term. We study uniform sampling and a common smoothness bound.
The original method also allows component-dependent sampling
probabilities. Start from $w_0$ with $R(w_0)<+\infty$. At epoch $s$,
write $w=w_s$, set $x_0=w$, and compute $g=\nabla F(w)$ once.
For $k=0,\ldots,m-1$, draw a fresh independent uniform component
$i_k$ and perform
\begin{equation}\label{eq:update}
 v_k=\nabla f_{i_k}(x_k)-\nabla f_{i_k}(w)+g,\qquad
 x_{k+1}=\operatorname{prox}_{\eta R}(x_k-\eta v_k).
\end{equation}
The arithmetic mean of the $m$ proximal outputs gives the next snapshot,
\begin{equation}\label{eq:snapshot}
 w_{s+1}=\frac{1}{m}\sum_{k=1}^{m}x_k .
\end{equation}
Return $w_S$ after $S$ epochs. Every inner output has finite
regularizer value, and convexity puts its average in the domain as
well. The average can be maintained as a running sum. The first
direction of every epoch equals $g$ since $x_0=w$.

Let $\E_k$ condition on the snapshot and the inner history just before
drawing $i_k$. Averaging the two sampled terms in \eqref{eq:update}
gives $\E_k v_k=\nabla F(x_k)$. Pushing this identity through the
proximal operator would require additional justification, as the next
example shows.

\subsection*{Two possible steps from the same optimum}
For $R(x)=\lambda |x|$, minimizing \eqref{eq:prox} separately on
$y>0$ and $y<0$ gives the candidates $u-\eta\lambda$ and
$u+\eta\lambda$. At zero the optimality condition accepts $u$ precisely
when $|u|\leq\eta\lambda$. Together these cases give soft thresholding,
\[
 \operatorname{prox}_{\eta R}(u)=
 \operatorname{sign}(u)\max\{|u|-\eta\lambda,0\},
 \qquad \operatorname{sign}(0)=0.
\]
Take $n=2$, $f_1(x)=x^2/2-x$, $f_2(x)=3x^2/2$, and $\lambda=1$.
Here $F(x)=x^2-x/2$, so $F'(0)=-1/2$ and $x_\star=0$.
Set the snapshot to $w=1$ and take $\eta=1/4$ to make the inner
steps easy to compute. The full gradient at the snapshot is $3/2$.
The first step applies the threshold $1/4$ to $1-(1/4)(3/2)=5/8$,
giving $x_1=3/8$. If $i_1=1$, then $v_1=x_1+1/2=7/8$.
The next input to the proximal operator is $5/32$, inside the
threshold interval, so $x_2=0$.

At this point, still within the epoch, the next draw gives
\[
 \begin{array}{c|ccc}
 i_2 & v_2 & x_2-\eta v_2 & x_3\\ \hline
 1 &  1/2 & -1/8 & 0\\
 2 & -3/2 &  3/8 & 1/8
 \end{array}
\]
The mean direction is $-1/2$, exactly $F'(0)$. A full-gradient proximal
step would threshold $1/8$ to zero. The mean of the two stochastic
outputs is $1/16$. Thus even at a solution, the expected stochastic
displacement can differ from the full displacement. Replacing the
snapshot by zero would make both directions equal to $F'(0)$ and both
outputs zero. This two-step calculation illustrates the estimator and
threshold at a chosen step size. Below we choose a smaller step size
to obtain a uniform guarantee over the whole problem class.

\section{Geometric decrease of the composite gap}
Two estimates connect the proximal update to $h$. One bounds the
noise in the smooth gradient using composite gaps. The other handles
the fact that the same noise also determines the next proximal point.

\begin{lemma}[Variance at a fixed snapshot]\label{lem:variance}
Under Assumption~\ref{ass:composite}, the error
$e_k=v_k-\nabla F(x_k)$ satisfies
\begin{equation}\label{eq:variance}
 \E_k\norm{e_k}^2\leq 4L\{h(x_k)+h(w)\}.
\end{equation}
\end{lemma}
\begin{proof}
Write $a_i(z)=\nabla f_i(z)-\nabla f_i(x_\star)$ and
$b_i(z)=f_i(z)-f_i(x_\star)-\ip{\nabla f_i(x_\star)}{z-x_\star}$.
Convexity gives $b_i\geq0$. Smoothness at $z-a_i(z)/L$ gives
$\norm{a_i(z)}^2\leq2Lb_i(z)$. At a composite solution,
$-\nabla F(x_\star)\in\partial R(x_\star)$, so
\[
 \frac1n\sum_i b_i(z)=F(z)-F(x_\star)
       -\ip{\nabla F(x_\star)}{z-x_\star}
       \leq P(z)-P(x_\star).
\]
For uniform $i$ the error in \eqref{eq:update} is the centered
version of $a_i(x_k)-a_i(w)$. Its variance is at most the second
moment of this difference, which is bounded by
$2\E_i\norm{a_i(x_k)}^2+2\E_i\norm{a_i(w)}^2$. Apply the preceding
two inequalities at $x_k$ and $w$ to obtain \eqref{eq:variance}.
\end{proof}

\subsection*{When does a zero coordinate stay zero?}
For $R(x)=\lambda\sum_j |x_j|$ the scalar threshold acts separately
on each coordinate. Consider one coordinate $j$ that the
full-gradient proximal step sends to zero. Its input to the threshold
is $u_j=(x_k)_j-\eta\nabla_jF(x_k)$, so $|u_j|\leq\eta\lambda$.
Let $M_j=\eta\lambda-|u_j|$ be its distance from the nearest edge
of the threshold interval. The stochastic input is $u_j-\eta(e_k)_j$.
If $|\eta(e_k)_j|\leq M_j$, it stays in the interval, including
at either endpoint. Thus, when $M_j>0$, Markov's inequality applied
to the squared coordinate error gives
\begin{equation}\label{eq:activation}
 \Pr\bigl((x_{k+1})_j\ne0\mid x_k,w,\text{ inner history}\bigr)
 \leq \min\!\left\{1,\frac{\eta^2\E_k[(e_k)_j^2]}{M_j^2}\right\}.
\end{equation}
This estimate uses the actual variance in the coordinate being
thresholded. If only the total variance is available, its bound in
\eqref{eq:variance} can be substituted for $\E_k[(e_k)_j^2]$.
In particular, evaluate the update at $x_k=x_\star$ with
$(x_\star)_j=0$ and $|\nabla_jF(x_\star)|<\lambda$. The margin is
then $\eta(\lambda-|\nabla_jF(x_\star)|)$. The chance of activating
this coordinate is at most
\[
 \min\!\left\{1,
       \frac{4Lh(w)}{(\lambda-|\nabla_jF(x_\star)|)^2}\right\}.
\]
Here the step size cancels because it scales both the error and the
width of the threshold interval. A snapshot close in objective value
therefore protects a zero coordinate having a strict margin.

The scalar example lets us calculate the probability exactly. Keep
$x_k=0$ and allow the snapshot to be any $w\geq0$. The two directions
are $-1/2+w$ and $-1/2-w$. The second produces a positive output
when $w>1/2$, and the first produces a negative one when $w>3/2$.
Consequently the chance of a nonzero output is zero for
$0\leq w\leq1/2$, one half for $1/2<w\leq3/2$, and one for
$w>3/2$. In particular the earlier snapshot $w=1$ falls in the
middle interval. Either direction has an error of magnitude $w$.
For $w\leq1/2$ the deterministic threshold test already settles both
outcomes, even though a variance bound alone may be positive.

What happens at an endpoint? Replace the linear term $-x$ in $f_1$
by $-2x$, leaving the other terms unchanged. Zero still minimizes the
composite objective, but now $F'(0)=-1$ and the exact input is the
upper threshold $\eta$. At $x_k=0$ and $0<w<1$, the stochastic inputs
are $\eta(1-w)$ and $\eta(1+w)$. The respective outputs are $0$
and $\eta w$. As $w$ decreases to zero, the expected squared
displacement is $\eta^2w^2/2$, yet the probability of a nonzero
output stays at one half. This is why a claim about the probability
of selecting a zero requires information beyond a bound on the
objective or displacement alone.

\begin{lemma}[One proximal step]\label{lem:step}
Let $D_k=\norm{x_k-x_\star}^2$. For $0<\eta\leq1/(2L)$,
\begin{equation}\label{eq:step}
 \E_k D_{k+1}+2\eta\,\E_k h(x_{k+1})
 \leq D_k+2\eta^2\E_k\norm{e_k}^2 .
\end{equation}
\end{lemma}
\begin{proof}
Write $x=x_k$, $y=x_{k+1}$ and $e=e_k$.
By proximal optimality $(x-y)/\eta-v_k\in\partial R(y)$. Smoothness
of $F$ between $x$ and $y$ and convexity of $F$ at $x$ give
$F(y)-F(x_\star)\leq\ip{\nabla F(x)}{y-x_\star}
+L\norm{y-x}^2/2$. Add the subgradient bound for $R(y)-R(x_\star)$
and expand $2\ip{x-y}{y-x_\star}$. This yields the pathwise inequality
\begin{equation}\label{eq:pathwise}
 D_{k+1}+2\eta h(y)\leq
 D_k-(1-L\eta)\norm{y-x}^2-2\eta\ip{e}{y-x_\star}.
\end{equation}
The last inner product does not have conditional mean zero because
$y$ uses $v_k$. Split $y-x_\star=(x-x_\star)+(y-x)$. The first
inner product vanishes in conditional expectation. For the second,
Young's inequality gives
\[
 -2\eta\ip{e}{y-x}
 \leq (1-L\eta)\norm{y-x}^2+
             \frac{\eta^2}{1-L\eta}\norm{e}^2 .
\]
The movement terms cancel and $1/(1-L\eta)\leq2$,
which gives \eqref{eq:step}.
\end{proof}

\begin{theorem}[Contraction of the averaged snapshot]\label{thm:linear}
Under Assumption~\ref{ass:composite}, take $0<\eta<1/(4L)$ and
choose $m$ so that
\begin{equation}\label{eq:rho}
 \rho=\frac{1}{\mu\eta m(1-4L\eta)}
       +\frac{4L\eta(m+1)}{m(1-4L\eta)}<1 .
\end{equation}
Then $\E h(w_S)\leq \rho^S h(w_0)$. In particular,
$\eta=1/(20L)$ and $m=\lceil 100L/\mu+1\rceil$ give $\rho\leq1/2$.
\end{theorem}
\begin{proof}
Condition on the start of the epoch, and let $\E_w$ indicate
expectation under this conditioning. Substitute \eqref{eq:variance}
in \eqref{eq:step} and sum from $k=0$ to $m-1$. The distances
telescope. The gaps in the variance estimate refer to the inputs
$x_0,\ldots,x_{m-1}$, whereas the left-hand side contains the
outputs $x_1,\ldots,x_m$. Their sums differ by $h(w)-h(x_m)$.
Using $D_m,h(x_m)\geq0$ gives
\[
 2\eta(1-4L\eta)\sum_{k=1}^m \E_w h(x_k)
 \leq \norm{w-x_\star}^2+8L\eta^2(m+1)h(w).
\]
Strong convexity of $P$ gives $\norm{w-x_\star}^2\leq2h(w)/\mu$.
Convexity and the choice \eqref{eq:snapshot} give
$h(w_{s+1})\leq m^{-1}\sum_{k=1}^m h(x_k)$ on each path.
Dividing by $2\eta m(1-4L\eta)$ now gives
$\E_w h(w_{s+1})\leq\rho h(w)$. Iterated expectation proves the
claim. At $\eta=1/(20L)$, the coefficient simplifies to
$1/4+(25L/\mu+1/4)/m$, at most $1/2$ for the stated $m$.
\end{proof}

\paragraph{Accuracy, gradients, and proximal calls.}
Let $\Delta_0=h(w_0)>0$. For $0<\tau<\Delta_0$, the explicit
parameters in Theorem~\ref{thm:linear} give $\E h(w_S)\leq\tau$
after $S=\lceil\log_2(\Delta_0/\tau)\rceil$ epochs. Each epoch
requires one full pass at its starting snapshot and $m$ proximal
calls. When snapshot component gradients are recomputed on demand,
the first direction is available from that full pass. The resulting
implementation uses at most $S[n+2(m-1)]$ component-gradient
evaluations and exactly $Sm$ proximal calls, with $O(d)$ auxiliary
vector storage. Keeping all $n$ snapshot component gradients instead
reduces the evaluation count to at most $S[n+m-1]$ and uses $O(nd)$
storage. These counts include the initial full pass. If
$\Delta_0\leq\tau$, the initial point already meets the target.

\paragraph{What the bound says about stationarity.}
There is also a guarantee for the exact mapping \eqref{eq:mapping} at
the returned snapshot. For $z$ in the domain of $R$, set
$y=\operatorname{prox}_{\eta R}(z-\eta\nabla F(z))$.
Its subgradient condition gives
$R(z)-R(y)\geq\ip{(z-y)/\eta-\nabla F(z)}{z-y}$.
Combining this with smoothness between $z$ and $y$ gives
\[
 h(z)\geq P(z)-P(y)\geq
 \eta(1-L\eta/2)\norm{G_\eta(z)}^2.
\]
Hence an objective target
$\tau=\eta(1-L\eta/2)\eps^2$ ensures
$\E\norm{G_\eta(w_S)}^2\leq\eps^2$. The proof bounds this quantity
without evaluating it. Computing it explicitly at the final snapshot
would require its full loss gradient and one additional proximal call.
In the soft-threshold example the exact mapping vanishes at zero even
though a single sampled step can leave zero.

\paragraph{A computable upper bound after one full step.}
The iteration count above depends on the initial gap, which can be
unknown in applications. Suppose we have computed the exact mapping
at a candidate snapshot $z$, and retain its full proximal output
$y=z-\eta G_\eta(z)$. What accuracy can we certify without knowing
$P(x_\star)$? The proximal optimality condition supplies a particular
subgradient of $R$ at $y$. Adding the smooth gradient there gives
\[
 s_y=G_\eta(z)+\nabla F(y)-\nabla F(z)\in\partial P(y),
 \qquad
 \norm{s_y}\leq(1+L\eta)\norm{G_\eta(z)} .
\]
For any $s_y\in\partial P(y)$, strong convexity bounds
$P(x_\star)$ below by
$P(y)+\ip{s_y}{x_\star-y}+\mu\norm{x_\star-y}^2/2$.
Minimizing the right-hand side over the displacement gives
$P(x_\star)\geq P(y)-\norm{s_y}^2/(2\mu)$. Combining these estimates,
\[
 P(y)-P(x_\star)\leq
 \frac{(1+L\eta)^2}{2\mu}\norm{G_\eta(z)}^2 .
\]
Thus a known lower bound on the strong convexity modulus and an upper
bound on $L$ turn a full step into an objective accuracy check for
its output. The right-hand side uses the mapping already computed at
$z$, so evaluating the check requires no additional loss gradient at
$y$. It certifies the particular point $y$ on this run.

The location of the certificate matters at a kink. Consider
$P(z)=z^2/2+|z|$ with $0<\eta<1$. When
$0<z\leq\eta/(1-\eta)$, soft thresholding sends
$(1-\eta)z$ to $y=0$. Then $G_\eta(z)=z/\eta$ while
$h(z)=z+z^2/2$. As $z$ approaches zero from the right, the ratio
$h(z)/|G_\eta(z)|^2$ grows without bound. The same step already
returns the minimizer, and the subgradient bound above applies
directly to that returned point.

\section{Recommended reading}

\paragraph{Variance-reduction methods.}
Basic guarantees \cite{ghadimi2013,gower2020,unifiedsgd2020}; gradient memories and control
variates \cite{sag2012,sdca2013,svrg2013,s2gd2013,saga2014,finito2014,proxsvrg2014}; sampling and acceleration \cite{catalyst2015,katyusha2016,svrgpp2016,katyushax2018,sagasampling2019,jacsketch2018,svrgsd2018,loopless2019,looplesssampling2021}; nonconvex and recursive
estimators \cite{reddi2016,allenzhu2016,natasha2017,sarah2017,isarah2018,scsg2017,spider2018,snvrg2018,spiderboost2019,proxsarah2020,zerosarah2021,page2021,nonconvexsampling2019}; momentum and adaptive schedules \cite{storm2019,hybrid2019,stormplus2021,superadam2021,metastorm2022,adaspider2022,jiang_adaptive2024,adasvrg2021,almosttune2020,adaptiveextra2022,alfpg2026};
second-order extensions \cite{ssrgd2019,natasha22018,svrc2019,svrcnewton2018}; lower bounds \cite{lower2023}.

\paragraph{Compositional optimization.}
Two-level  approximation \cite{scgd2014,asc2017,nasa2020,nearlyeasy2020}; finite-sum and recursive
estimators \cite{lian2017,compavg2018,civr2019,sarahcomp2019}; multilevel tracking \cite{nested2019,jiang_multilevel2022,levelindependent2020,jiang_revisiting2025};
coupled and partially observed blocks \cite{fccotheory2022,jiang_msvr2022,weakcomp2023,jiang_fcco2026,momentumcomp2025}; projection-free
methods \cite{vrfw2016,projectioncomp2022,jiang_projection2024,scgpp2019,jiang_projection2026}; statistical-model applications and federated
extensions \cite{jiang_models2023,fednest2022,jiang_models2026,localcomp2022}.

\paragraph{Sign-based optimization.}
Quantization, signSGD, majority voting, and error feedback \cite{qsgd2017,terngrad2017,signsgd2018,majority2019,errorfeedback2019};
variance-reduced sign updates and Lion \cite{jiang_sign2024,lion2023,jiang_lion2026}; compressed gradient
tracking \cite{diana2019,marina2021,jiang_distributed2026,ef212021,dasha2022}. Related distributed control-variate methods include
SCAFFOLD, FedPAGE, decentralized hybrid estimators, and ProxSkip \cite{scaffold2020,fedpage2021,hybriddecentral2021,proxskip2022}.

\paragraph{Minimax optimization.}
Finite-sum saddle-point methods, matrix games, and variance-reduced
extragradient \cite{saddle2016,matrixgames2019,svre2019,catalystminimax2020}; recursive, hybrid, adaptive, and decentralized
nonconvex minimax methods \cite{sreda2020,hybridminimax2020,adgda2023,dream2024}; a variational-inequality treatment \cite{vi2022}.


\end{document}